\documentclass[11pt,reqno]{amsart}
\usepackage[T1]{fontenc}
\usepackage[utf8]{inputenc}
\usepackage{lmodern}
\usepackage{amsmath,amssymb,amsthm,mathtools}
\usepackage[margin=1.08in]{geometry}
\usepackage{microtype}
\usepackage{enumitem}
\usepackage{xcolor}
\usepackage[colorlinks=true,linkcolor=blue,citecolor=blue,urlcolor=blue]{hyperref}
\usepackage[capitalise,noabbrev]{cleveref}

\setlist[enumerate]{label=\textup{(\roman*)},leftmargin=*,itemsep=3pt}
\numberwithin{equation}{section}
\newtheorem{theorem}{Theorem}[section]
\newtheorem{proposition}[theorem]{Proposition}
\newtheorem{lemma}[theorem]{Lemma}
\newtheorem{corollary}[theorem]{Corollary}
\theoremstyle{definition}
\newtheorem{definition}[theorem]{Definition}
\newtheorem{example}[theorem]{Example}
\theoremstyle{remark}
\newtheorem{remark}[theorem]{Remark}

\newcommand{\kk}{k}
\newcommand{\eps}{\varepsilon}
\newcommand{\op}{\mathrm{op}}
\allowdisplaybreaks[2]

\DeclareMathOperator{\Hom}{Hom}
\DeclareMathOperator{\End}{End}
\DeclareMathOperator{\Ext}{Ext}
\DeclareMathOperator{\hdet}{hdet}
\newcommand{\uHom}{\underline{\Hom}}
\newcommand{\uEnd}{\underline{\End}}
\newcommand{\uExt}{\underline{\Ext}}
\newcommand{\GrL}{\operatorname{Gr}_{\mathrm l}}
\newcommand{\GrR}{\operatorname{Gr}_{\mathrm r}}
\newcommand{\arxivref}[1]{\href{https://arxiv.org/abs/#1}{arXiv:#1}}

\title[The Auslander isomorphism for actions of semisimple Hopf algebras]
  {The Auslander isomorphism for actions \\ of semisimple Hopf algebras}
\author[Andrea Sciandra]{Andrea Sciandra}
\address{D\'epartement de Math\'ematique, Universit\'e Libre de Bruxelles,
Boulevard du Triomphe, B-1050 Brussels, Belgium}
\email{andrea.sciandra@ulb.be}
\urladdr{\url{www.andreasciandra.com}}

\date{}

\begin{document}
\begin{abstract}
For a graded quotient map \(R\to Q\), we give a local cohomology
criterion ensuring that the induced maps
\(\uExt_R^i(Q,R)\to\uExt_R^i(Q,Q)\) are split injections of graded
left \(R\)-modules for all \(i\geq 0\). We apply this result to homogeneous, inner-faithful actions of
finite-dimensional semisimple Hopf algebras \(H\) with trivial
homological determinant on two-sided noetherian connected graded
AS-Gorenstein algebras \(A\) over an arbitrary field. We prove that
the Auslander map \(A\#H\to\End_{A^H}(A_{A^H})\) is an isomorphism
of graded algebras whenever the quotient of \(A\#H\) by the ideal
generated by \(1\#t\) has finite projective dimension as a right
\(A\)-module, where \(t\) is the normalized integral of \(H\). When \(A\) has finite global dimension, this settles the conjecture
of Chan, Kirkman, Walton and Zhang. Moreover, we determine the kernel of the Auslander map via the Hopf image of the action and establish
tensor-product and filtered versions of the isomorphism. 
\end{abstract}

\maketitle
\tableofcontents

\section{Introduction}\label{sec:intro}

Auslander's theorem \cite[Proposition~3.4]{Aus} plays a central role
in the classical McKay correspondence. Let \(S=\kk[x_1,\ldots,x_n]\)
over a field \(\kk\), and let \(G\subseteq\mathrm{GL}_n(\kk)\) be a
finite subgroup of order invertible in \(\kk\). If \(G\) is small,
meaning that it contains no pseudoreflections, the natural map
\(S\#\kk G\to\uEnd_{S^G}(S_{S^G})\) is an isomorphism of graded
algebras \cite[Theorem~5.15]{LueWie}. This applies in particular
when \(G\subseteq\mathrm{SL}_n(\kk)\).

Artin and Schelter introduced a notion of regularity for graded
algebras that includes polynomial rings \cite{AS}. In their work
on the noncommutative McKay correspondence, Chan, Kirkman, Walton
and Zhang \cite{CKWZ,CKWZII} conjectured an analogous isomorphism
for homogeneous, inner-faithful actions of semisimple Hopf algebras
with trivial homological determinant on noetherian AS-regular
algebras and they proved
the conjecture in global dimension two \cite[Theorem~0.3]{CKWZ}.

Mori and Ueyama related the Auslander isomorphism to ampleness for
finite group actions \cite[Theorem~3.10]{MU}. Bao, He and Zhang
introduced pertinency, the drop in Gelfand--Kirillov dimension from
the smash product to its integral quotient. Under their
Cohen--Macaulay hypotheses, the Auslander isomorphism is equivalent
to pertinency at least two \cite[Theorem~0.3]{BHZ}. The Auslander
isomorphism has also been studied for group actions and coactions
on graded down-up algebras \cite{BHZ2,CKZ} and for permutation
actions on \((-1)\)-skew polynomial rings \cite{GKMW}. 

Li and Zhu recently obtained two cases of the conjecture for noetherian connected
graded AS-regular algebras \(A\) over a field of characteristic zero. When \(A\) satisfies a polynomial identity, they prove that
\(A\#H\) is prime and the Auslander map is injective for every
homogeneous inner-faithful action of a finite-dimensional
semisimple Hopf algebra \(H\)
\cite[Theorem~1.4(1) and Corollary~4.8]{LZ}. If the homological determinant is trivial, they prove that the
Auslander map is an isomorphism \cite[Theorem~1.4(2)]{LZ},
extending Zhu's earlier result for finite group actions and
coactions \cite[Theorem~1.27]{Zhu}. If, in addition,
\(\operatorname{GKdim}A\geq2\), they obtain \(p(A,H)\geq2\)
\cite[Corollary~4.18]{LZ}.
For faithful
graded actions of nontrivial finite groups with trivial homological
determinant, they also obtain the isomorphism when \(A\) is Koszul
and GK-Cohen--Macaulay with \(\operatorname{GKdim}A\geq2\)
\cite[Theorem~1.2]{LZ}. \medskip

In this paper, the base field \(\kk\) is arbitrary. The first main result of this paper is \Cref{thm:split} that gives a change-of-coefficients theorem for a locally
finite, nonnegatively graded noetherian algebra \(R\) satisfying
\eqref{eq:dualizing}. Let \(J\) be a homogeneous two-sided ideal
stable under the graded automorphism \(\nu:R\to R\) in \eqref{eq:dualizing} and
set \(Q:=R/J\). If \(Q\) has a bounded resolution by finitely
generated graded projective right \(R\)-modules, the quotient map $\pi:R\to Q$
induces split injections of graded left \(R\)-modules
\[
\pi_*:\uExt_R^i(Q,R)\longrightarrow\uExt_R^i(Q,Q)\qquad i\geq 0.
\]
For a finite-dimensional semisimple Hopf algebra \(H\) acting on
\(A\), define \(R:=A\#H\), \(e:=1\#t\), and \(Q:=R/ReR\), where \(t\)
is the normalized integral of \(H\). The change-of-coefficients theorem yields the following Auslander isomorphism for semisimple Hopf actions.

\begin{theorem}\label{thm:auslander}
Let \(A\) be a noetherian connected graded AS-Gorenstein
\(\kk\)-algebra of finite global dimension. Let \(H\) be a
finite-dimensional semisimple Hopf algebra acting on \(A\) as a graded
left module algebra. Suppose that the action is inner faithful and
\(\hdet_A=\eps_H\). Then the map
\begin{equation}\label{eq:phi}
 \Phi\colon A\#H\longrightarrow\uEnd_{A^H}(A_{A^H}),
 \qquad \Phi(a\#h)(x)=a(h\cdot x),
\end{equation}
is an isomorphism of graded algebras.
\end{theorem}

The triviality of the homological determinant ensures that
\(\nu(ReR)=ReR\) by \cref{lem:stable}. The splitting in degree
one and the idempotence of \(ReR\) give \(\uExt_R^1(Q,R)=0\).
In degree zero, left \(R\)-linearity of the retraction and inner
faithfulness give \(\uHom_R(Q,R)=0\). These two vanishings
allow us to apply Buchweitz's criterion (\cref{cor:Buccriterion}) and obtain \cref{thm:auslander}. 

\Cref{cor:relative} extends
\cref{thm:auslander} by replacing the finite global dimension
hypothesis on \(A\) with the weaker assumption that \(Q\) has
finite projective dimension as a right \(A\)-module.
\Cref{thm:auslander} settles the conjecture
of Chan, Kirkman, Walton and Zhang. In particular, it removes the conjectural assumption in
\cite[Theorem~A]{CKWZII}, which establishes a bijection between the
isomorphism classes of simple left \(H\)-modules and those of
indecomposable direct summands of \(A\) as a left \(A^H\)-module. Bao, He and Zhang conjectured that trivial homological determinant
implies \(p(A,H)\geq 2\) for homogeneous inner-faithful actions of
finite-dimensional semisimple Hopf algebras on noetherian connected
graded AS-regular algebras that are GK-Cohen--Macaulay and have
\(\operatorname{GKdim}A\geq 2\) \cite[Conjecture~0.4]{BHZ}.
The Auslander isomorphism for these actions follows from
\cref{thm:auslander}. By \cite[Theorem~0.3]{BHZ}, it gives the
required lower bound on pertinency, proving their conjecture.

For \(A\) as in \cref{thm:auslander}, \cref{cor:hopf-image} gives
surjectivity of the Auslander map for homogeneous actions of
finite-dimensional semisimple Hopf algebras with trivial homological
determinant. If \(H/J\) is the Hopf image of the action, the kernel
is \(A\otimes_\kk J\). The isomorphism is preserved under tensoring
with any unital \(\kk\)-algebra carrying the trivial \(H\)-action
(\cref{cor:tensor}) and lifts to filtered actions whose associated
graded action satisfies the hypotheses of \cref{thm:auslander}
(\cref{cor:filtered}).

\section{Preliminaries}\label{sec:prelim}

We fix the grading and homological conventions first, then we recall the
results on Hopf actions and local cohomology used in the proof. The
terminology for graded modules follows \cite[Section~2.1]{RR} and
\cite[Section~2.1]{LW}. 

\subsection{Graded homological algebra}

All algebras and tensor products are over the field \(\kk\). An algebra
\(R=\bigoplus_{n\in\mathbb Z}R_n\) is \emph{locally finite} if every
\(R_n\) is finite-dimensional, \emph{commonly graded} if it is locally
finite and bounded below (i.e.\ there exists \(N\) such that \(R_n=0\) for all \(n<N\)), and \emph{connected graded} if it is
nonnegatively graded with \(R_0=\kk\). For a graded right $R$-module \(M=\bigoplus_nM_n\), the compatibility
condition is \(M_iR_j\subseteq M_{i+j}\) and a homogeneous map of degree \(a\) sends \(M_n\) into \(N_{n+a}\).
Write \(\GrR R\) and \(\GrL R\) for the categories of graded right and
left $R$-modules with degree-zero maps. For \(\Hom\), \(\End\),
\(\Ext\), and \(\operatorname{pd}\), the subscript is \(R\) for right
modules and the opposite algebra \(R^\op\) with reversed multiplication for left modules. An underline includes all
internal degrees. With \(M(a)_n=M_{n+a}\), we have
\[
 \uHom_R(M,N)
   =\bigoplus_{a\in\mathbb Z}\Hom_{\GrR R}(M,N(a)),\qquad
 \uExt_R^i(M,N)
   =\bigoplus_{a\in\mathbb Z}\Ext_{\GrR R}^i(M,N(a)).
\]
The
enveloping algebra \(R^e=R\otimes_\kk R^\op\) acts on a bimodule by
\((r\otimes s^{\op})m=rms=m(s\otimes r^{\op})\). The graded dual is
\((M')_n=\Hom_\kk(M_{-n},\kk)\); on a bimodule,
\((r\varphi s)(m)=\varphi(smr)\). This contravariant functor is exact,
since vector-space duality is exact in each degree. The evaluation
map \(M\to M''\) is an isomorphism when \(M\) is locally finite. For a graded automorphism \(\nu:R\to R\), the left twist \({}_\nu M\) has
action \(r\cdot m=\nu(r)m\), and the right twist \(M_\nu\) has
action \(m\cdot r=m\nu(r)\). In \({}_\nu R_1\), the subscript
\(1\) means the untwisted right action, with the same conventions as in \cite[Section~1]{RRZ}. \medskip

We recall that a graded right $R$-module \(P\) is \emph{projective} if
\(\Hom_{\GrR R}(P,-)\) is exact, while a graded right $R$-module \(E\) is \emph{injective} if
\(\Hom_{\GrR R}(-,E)\) is exact. The analogous definitions apply to
left modules, see \cite[Sections~2.2--2.3]{Weibel}. Every finitely
generated graded projective is a direct summand of a finite sum of
shifts of \(R\): choose homogeneous generators and split the resulting
graded free surjection. A module is \emph{graded-perfect} if it admits
a bounded resolution by such projectives \cite[Section~2.1]{RR}. \medskip

We will work with cohomological complexes: \(d_X^n:X^n\to X^{n+1}\) and
\(H^n(X)=\ker d_X^n/\operatorname{im}d_X^{n-1}\). These are called \emph{acyclic} when all their cohomology groups vanish. For \(c\in\mathbb Z\), we write \(X[c]\) for the cohomological shift of \(X^\bullet\) defined by $(X[c])^n=X^{n+c}$, $d_{X[c]}^n=(-1)^c d_X^{n+c}$.
A chain map commutes with the differentials and it is a
\emph{quasi-isomorphism} when it induces isomorphisms on cohomology.
Maps \(f,g:X^{\bullet}\to Y^{\bullet}\) are homotopic if \(f-g=d_Yh+hd_X\) for a map
\(h:X^{\bullet}\to Y^{\bullet}\) of cohomological degree \(-1\). A homotopy equivalence is a
chain map with an inverse up to homotopy
\cite[Sections~1.1 and~1.4]{Weibel}.
Projective resolutions lie in degrees at most zero, and injective resolutions in degrees at least zero. Let \(M\) and \(N\) be graded right \(R\)-modules, regarded as complexes
concentrated in cohomological degree zero. Let \(P^\bullet\to M\)
be a graded projective resolution and let
\(N\to E^\bullet\) be a graded injective resolution. Applying \cite[Theorem~2.7.6]{Weibel} to \(M\) and \(N(s)\)
in each internal degree \(s\) gives
\[
  \uExt_R^i(M,N)
  \cong H^i\bigl(\uHom_R(P^\bullet,N)\bigr)
  \cong H^i\bigl(\uHom_R(M,E^\bullet)\bigr)
  \qquad i\geq 0.
\]
The two Hom complexes have terms \(\uHom_R(P^{-i},N)\) and
\(\uHom_R(M,E^i)\) in cohomological degree \(i\), respectively.
Both terms vanish for \(i<0\), and we set \(\uExt_R^i(M,N)=0\)
in these degrees.

The Hom complex has differential \(d(f)=d_Yf-(-1)^nfd_X\)
on a map \(f:X^\bullet\to Y^\bullet\) of cohomological degree \(n\).
In particular, \((X')^n=(X^{-n})'\) with this Hom differential. The tensor product complex has terms
\((X\otimes Y)^n=\bigoplus_{p+q=n}X^p\otimes Y^q\) and differential
\[
  d(x\otimes y)=d_Xx\otimes y+(-1)^p x\otimes d_Yy
  \qquad x\in X^p,\ y\in Y^q,
\]
see \cite[Sections~1.2 and~2.7]{Weibel}.
In the tensor products used below, one factor is bounded, so
the direct sum in each total degree is finite.
Tensoring with a bounded complex
of projectives preserves quasi-isomorphisms: filter it by its terms
and use the exactness of tensoring with each projective term;
compare with \cite[Acyclic Assembly Lemma~2.7.3]{Weibel}.

For a cohomological complex \(X^\bullet\), its \emph{good truncation}
at degree \(b\) is the subcomplex \(\tau_{\le b}X^\bullet\) given by
\[
  (\tau_{\le b}X^\bullet)^j=
  \begin{cases}
    X^j, & j<b,\\
    \ker d_X^b, & j=b,\\
    0, & j>b.
  \end{cases}
\]
The differentials are induced by those of \(X^\bullet\), with
\(d_X^{b-1}\) taking values in \(\ker d_X^b\). Besides the inclusion
\(\tau_{\le b}X^\bullet\hookrightarrow X^\bullet\), there is a
canonical map \(\tau_{\le b}X^\bullet\to H^b(X^\bullet)[-b]\)
given in degree \(b\) by \(x\mapsto[x]\); see \cite[Truncations~1.2.7]{Weibel} for the homological convention.\medskip

\noindent\textbf{Artin--Schelter Gorenstein algebras.} The projective dimension of a module is the least length of a
projective resolution, or infinity if no finite one exists; injective
dimension is defined analogously. The right global dimension for $R$ is the
supremum of the projective dimensions of right $R$-modules. For a
two-sided noetherian ring the left and right global dimensions agree
\cite[Definition~4.1.1, Theorem~4.1.2 and the following remark]{Weibel}.

Artin--Schelter algebras were introduced in \cite{AS}; we
recall the condition in the form of
\cite[Definition~1.1]{KKZ}.

\begin{definition}\label[definition]{def:as}
A connected locally finite graded algebra \(A\) is
\emph{Artin–Schelter Gorenstein} (AS-Gorenstein) of dimension \(d\in\mathbb N\) and index \(\ell\in\mathbb Z\) if its
left and right regular modules both have injective dimension \(d\) and
\[
\uExt_A^i(\kk,A)=\uExt_{A^\op}^i(\kk,A)=0\quad i\ne d, \qquad\uExt_A^d(\kk,A)\cong\kk(\ell),\quad\uExt_{A^\op}^d(\kk,A)\cong\kk(\ell)
\]
where \(\uExt_A\) is computed with right modules and \(\uExt_{A^\op}\)
with left modules.
\end{definition}

An AS-Gorenstein algebra is called \emph{AS-regular} in
\cite[Definition~1.1]{KKZ} and \cite[Definition~1.1]{CKWZ} if, in
addition, it has finite (graded) global dimension and finite Gelfand--Kirillov
dimension. The convention of \cite[Definition~1.1]{RRZ} omits the
Gelfand--Kirillov condition. For a connected graded right noetherian algebra, finite global
dimension implies finite Gelfand--Kirillov dimension
\cite[Theorem~0.3]{SZ}. 

\subsection{Hopf actions and smash products}

Let $H$ be a Hopf algebra. We use Sweedler's notation \(\Delta(h)=\sum h_{(1)}\otimes h_{(2)}\) for computations involving the comultiplication, the counit is denoted by \(\eps_H\) and the antipode by \(S_H\). A graded left \(H\)-module algebra
satisfies
\[
 h\cdot(ab)=\sum(h_{(1)}\cdot a)(h_{(2)}\cdot b),\qquad
 h\cdot1=\eps_H(h)1,\qquad H\cdot A_n\subseteq A_n.
\]
Its invariant subalgebra is
\(A^H=\{a\in A:h\cdot a=\eps_H(h)a\text{ for all }h\in H\}\).
The smash product algebra \(A\#H\) has underlying vector space \(A\otimes H\), multiplication
\[
 (a\#h)(b\#g)=\sum a(h_{(1)}\cdot b)\#h_{(2)}g.
\]
and unit \(1_A\#1_H\). 
We recall that the antipode of a finite-dimensional Hopf algebra
is bijective. 
The tensor product of left $H$-modules carries the diagonal action
\(h\cdot(v\otimes w)=\sum h_{(1)}v\otimes h_{(2)}w\). 
Recall also that a \emph{Hopf
ideal} of \(H\) is a two-sided ideal \(I\) such that
\(\Delta(I)\subseteq I\otimes H+H\otimes I\), \(\eps_H(I)=0\) and
\(S_H(I)\subseteq I\). We refer the reader to \cite{Montgomery} for more details about Hopf algebras and smash products.

\begin{definition}[{\cite[Definition~1.5]{CKWZ}}]\label[definition]{def:inner-faithful}
A left \(H\)-module $M$ is \emph{inner faithful} if $IM\not=0$ for every nonzero Hopf ideal $I$ of $H$.
\end{definition}

Thus an action is inner faithful when it does not factor through a
proper Hopf quotient of \(H\). For a group algebra \(H=\kk G\) this
means that \(G\) acts faithfully. Actions of the dual \((\kk G)^*\) of
a finite group algebra are the same as \(G\)-gradings: the delta
functions \(\delta_g\) act as mutually orthogonal projections onto
components \(A^{(g)}\), and the module-algebra identity is precisely
\(A^{(g)}A^{(h)}\subseteq A^{(gh)}\), with \(1\in A^{(1_G)}\); see
\cite[Section~1.6]{Montgomery} for the module--comodule correspondence
behind this description.

Recall that semisimplicity of the finite-dimensional algebra \(H\)
means that its modules are direct sums of simple modules, or
equivalently that every short exact sequence of \(H\)-modules splits. In fact, semisimplicity as an algebra already forces
\(\dim_\kk H<\infty\) for a Hopf algebra over a field, see e.g.\ \cite[Proposition~2.1(1)]{Ag}.
For a semisimple \(H\), there is a normalized two-sided integral
\(t\) satisfying \(\eps_H(t)=1\) and
\(ht=th=\eps_H(h)t\); this is the Hopf-algebra Maschke theorem
\cite[Chapter~2]{Montgomery}. Thus \(t^2=t\), and \(t\cdot-\colon A\rightarrow A^H\), \(a\mapsto t\cdot a,
\)
is a \(\kk\)-linear retraction of the inclusion \(A^H\hookrightarrow A\).

\subsection{Local cohomology and duality}\label{subsec:balanced}

Let \(R\) be two-sided noetherian, locally finite and nonnegatively
graded. Its \emph{graded radical}, the intersection of the maximal
graded right ideals, is
\(\mathfrak m_R=\operatorname{rad}(R_0)\oplus R_{\geq1}\), where
\(\operatorname{rad}(R_0)\) is the Jacobson radical of the
finite-dimensional algebra \(R_0\). In particular,
\(\mathfrak m_R=R_{\geq1}\) when \(R_0\) is semisimple, see \cite[Section~2.1]{RR}.
For a graded right $R$-module \(M\), define
\[
 \Gamma_R(M):=\{m\in M\ |\ mR_{\geq n}=0\text{ for some }n\in\mathbb{N}\}.
\]
Since \(R\) is right noetherian, \(\mathfrak m_R\) is a finitely
generated right ideal, so \(\mathfrak m_R/\mathfrak m_R^2\) is a finitely
generated module over the finite-dimensional algebra
\(R/\mathfrak m_R\), hence finite-dimensional. By \cite[Lemma~2.6]{LSW}, the two filtrations
are cofinal, so for each \(n\geq1\) there is an \(r\geq1\) with
\(\mathfrak m_R^r\subseteq R_{\geq n}\), and for each \(r\geq1\)
there is an \(n\geq1\) with \(R_{\geq n}\subseteq\mathfrak m_R^r\). Thus
\[
  \Gamma_R(M)=\{m\in M\mid m\mathfrak m_R^r=0 \text{ for some }r\ge1\}.
\]
A graded right \(R\)-module \(M\) is \emph{torsion} if
\(\Gamma_R(M)=M\). The \emph{local cohomology} functors \(H_R^j\)
are the right derived functors of the left exact functor \(\Gamma_R\).
For an injective resolution \(M\to E^\bullet\) in the category of
graded right \(R\)-modules, set
\[
H_R^j(M):=H^j(\Gamma_R(E^\bullet)) \qquad j\geq 0.
\]
Here \(\Gamma_R(E^\bullet)\) is the subcomplex with terms
\(\Gamma_R(E^i)\) and differentials given by the restrictions of
those of \(E^\bullet\), see \cite[Section~2.3]{LW} for the graded
noncommutative setting and \cite[Section~4.6]{Weibel} for the
classical commutative construction. A graded right \(R\)-module \(N\) is \emph{\(\Gamma_R\)-acyclic}
if \(H_R^j(N)=0\) for every \(j>0\). By Leray's acyclicity lemma
\cite[Lemma~13.16.7]{Stacks}, any bounded-below resolution
\(M\to L^\bullet\) by \(\Gamma_R\)-acyclic graded right \(R\)-modules
computes local cohomology, giving $H_R^j(M)\cong H^j(\Gamma_R(L^\bullet))$, for $j\geq 0$. The \emph{cohomological dimension} of \(\Gamma_R\) is the
supremum of the integers \(j\geq 0\) for which \(H_R^j(M)\ne 0\)
for some graded right \(R\)-module \(M\).\medskip

We write \(\mathrm R\Gamma_R\) and \(\mathrm R\Gamma_{R^\op}\)
for derived torsion on graded right and left \(R\)-modules,
respectively. The corresponding left local cohomology functors
are denoted by \(H_{R^\op}^j\). A bounded complex \(D\) of graded \(R\)-bimodules is a
\emph{dualizing complex} if its cohomology modules are finitely
generated on both sides, \(D\) has finite injective dimension over
both \(R\) and \(R^\op\), and the maps induced by left and right
multiplication, respectively,
\[
  R\longrightarrow \mathrm R\uHom_R(D,D),\qquad
  R\longrightarrow \mathrm R\uHom_{R^\op}(D,D)
\]
induce isomorphisms on cohomology as graded \(R\)-bimodules.
Here \(\mathrm R\uHom\) denotes derived graded Hom. The complex
\(D\) is \emph{balanced} if $\mathrm R\Gamma_R(D)\simeq R'\simeq \mathrm R\Gamma_{R^\op}(D)$, where \(R'\) is placed in cohomological degree zero and
\(\simeq\) denotes equivalence through quasi-isomorphisms of
graded \(R\)-bimodule complexes \cite[Definition~2.19]{LW}. \medskip

\noindent\textbf{Top local cohomology and the Nakayama automorphism.}
Let \(A\) be a noetherian connected graded AS-Gorenstein algebra
of dimension \(d\) and index \(\ell\). By \cite[Lemma~1.6]{KKZ}, \(A\) admits a balanced dualizing complex
\(D_A\simeq{}_\sigma A_1(-\ell)[d]\) for some graded automorphism
\(\sigma\). By \cite[Theorem~2.21]{LW},
\(D_A\simeq(\mathrm R\Gamma_{A^\op}(A))'\).
Since the graded dual is exact and reverses cohomological degrees,
\(H_{A^\op}^j(A)=0\) for \(j\ne d\), and
\[
  \bigl(H_{A^\op}^d(A)\bigr)'
  \cong H^{-d}(D_A)
  \cong {}_\sigma A_1(-\ell)
\]
as graded \(A\)-bimodules. Following \cite[Definition~3.3(c)]{RRZ},
we denote this Nakayama automorphism by \(\mu_A\).
Equivalently, working with graded left \(A^e\)-modules gives
\(\uExt^d_{(A^e)^\op}(A,A^e)\cong{}_1A_{\mu_A}(\ell)\),
with the twist on the right \cite[Lemma~3.5]{RRZ}.
Thus the Nakayama automorphism records the discrepancy between the
two actions on the dual of top local cohomology. It is determined
up to an inner automorphism (conjugation by a unit); for the graded
bimodule identifications here the unit has degree zero
\cite[Lemma~1.7(c,d)]{RRZ}.\medskip

\noindent\textbf{Homological determinant.}
Suppose that a finite-dimensional semisimple Hopf algebra \(H\)
acts on \(A\) as a graded left module algebra. The graded dual
\(Y:=\bigl(H^d_{A^\op}(A)\bigr)'\) considered above carries a graded
right \(A\#H\)-module structure, and it is isomorphic to a shift of \(A\) as a
left and as a right \(A\)-module. Restricting along the inclusion \(H\hookrightarrow A\#H\) gives the right \(H\)-action on \(Y\).
Since \(1_A\#h\) has degree zero, this action preserves each homogeneous
component of \(Y\). The lowest nonzero component is one-dimensional
because \(Y\) is a shift of the connected graded algebra \(A\).
If \(y\) spans this component, the restricted action defines an algebra
homomorphism \(\eta_A\colon H\to\kk\) such that
\begin{equation}\label{eq:eta}
 y\cdot h=\eta_A(h)\,y\qquad \text{for all}\ h\in H,
\end{equation}
see \cite[(3.2.1)--(3.2.2)]{KKZ}. We now recall the definition of homological determinant that will be crucial in the following.

\begin{definition}[{\cite[Definition~3.3]{KKZ}}]\label[definition]{def:hdet}
Let \(H\) and \(A\) be as above, and let \(\eta_A\) be the character
in \eqref{eq:eta}. The \emph{homological determinant} of the
\(H\)-action on \(A\) is the algebra homomorphism
\[
\hdet_A=\eta_AS_H:H\longrightarrow\kk.
\]
The homological determinant is
\emph{trivial} if \(\hdet_A=\eps_H\).
\end{definition}

Since \(S_H\) is an anti-automorphism, \(\hdet_A\) is again an algebra morphism \(H\to\kk\) \cite[Remark~3.4(a)]{KKZ}. If \(A\) is
AS-regular, \(\eta_A\) is also the character of the left \(H\)-action on
\(\uExt_{A^\op}^d(\kk,\kk)\), the top Ext line for left \(A\)-modules
\cite[Lemma~5.10(c)]{KKZ}. Thus \cref{def:hdet} agrees with
\cite[Definition~1.6]{CKWZ}, so the condition
\(\hdet_A=\eps_H\) in \cref{thm:auslander} is precisely the one of
\cite[Conjecture~0.2]{CKWZ}. For a finite group acting linearly on a
polynomial ring, the homological determinant is the usual determinant. 

\section{Change of coefficients for a graded-perfect quotient}\label{sec:split}

In this section, let \(R\) be a graded algebra, \(J\) a homogeneous two-sided ideal
of \(R\), and \(\pi\colon R\to Q:=R/J\) the quotient map. In \cref{thm:split} we give conditions under which postcomposition
with \(\pi\) induces, for every $i\geq0$, split monomorphisms
\[
\pi_*:\uExt_R^i(Q,R)\longrightarrow\uExt_R^i(Q,Q)
\] 
of graded left \(R\)-modules, with the actions induced by left multiplication on the coefficient bimodules \(R\) and \(Q\). We first show how a quasi-isomorphism from the Hom complex computing
\(\uExt_R^\bullet(Q,R)\) to a complex of graded left \(Q\)-modules
yields a graded left \(R\)-linear retraction of \(\pi_*\).

\begin{lemma}\label[lemma]{lem:factorization}
Let \(P^\bullet\to Q\) be a bounded resolution by finitely
generated graded projective right \(R\)-modules. 
Suppose there is a complex \(Y^\bullet\) of graded left \(Q\)-modules
and a left \(R\)-linear quasi-isomorphism
\(\alpha:\uHom_R(P^\bullet,R)\to Y^\bullet\).
Then the quotient map \(\pi\colon R\to Q\) induces,
for every \(i\geq0\), split monomorphisms
\[
 \pi_*\colon \uExt_R^i(Q,R)\longrightarrow\uExt_R^i(Q,Q)
\]
of graded left \(R\)-modules.
\end{lemma}

\begin{proof}
Regard \(Y^\bullet\) as a complex of left \(R\)-modules through the projection \(\pi\),
so that \(JY^\bullet=0\). Set \(U^\bullet:=\uHom_R(P^\bullet,R)\). Since \(\alpha\) is left \(R\)-linear,
\(\alpha(JU^\bullet)\subseteq JY^\bullet=0\). Since \(Q\otimes_RU^\bullet\cong U^\bullet/JU^\bullet\), the map \(\alpha\)
factors through a left \(Q\)-linear chain map
\(\beta(q\otimes f)=q\,\alpha(f)\):
\[
U^\bullet\xrightarrow{\iota}Q\otimes_RU^\bullet\xrightarrow{\beta}Y^\bullet,
 \qquad \iota(f)=1_Q\otimes f,
 \qquad \alpha=\beta\iota.
\]
The tensor--Hom evaluation for finitely generated projectives gives
an isomorphism of complexes
\[
 \Theta\colon Q\otimes_R U^\bullet
 \longrightarrow \uHom_R(P^\bullet,Q),
 \qquad q\otimes f\longmapsto [p\mapsto q\,\pi(f(p))],
\]
cf.~\cite[Lemma~2.12(1)]{RR}. Since \(\Theta(\iota(f))(p)=\pi(f(p))\), the composite
\(\Theta\iota\) is postcomposition with \(\pi\).
Thus \(\pi_*=H^i(\Theta) H^i(\iota)\).
As \(\alpha=\beta\iota\) is a quasi-isomorphism, we can define
the graded left \(R\)-linear map $\rho_i:=(H^i(\alpha))^{-1} H^i(\beta)(H^i(\Theta))^{-1}$, which is a retraction of \(\pi_*\).
\end{proof}

For the rest of this section, \(R\) is two-sided noetherian, locally
finite and nonnegatively graded. Suppose that, for a graded
automorphism \(\nu:R\to R\), \(a\in\mathbb{Z}\), and \(b\in\mathbb{N}\), we have
\begin{equation}\label{eq:dualizing}
 H_R^j(R)=0\quad \text{for}\ j\ne b,\qquad H_R^b(R)\cong\omega',
 \qquad \omega:={}_\nu R_1(-a),
\end{equation}
as graded $R$-bimodules. Local cohomology can be computed from an
injective resolution in graded bimodules, since restriction to right
modules preserves injectives, as checked below. This also specifies
the bimodule structure in \eqref{eq:dualizing}.

\begin{lemma}\label[lemma]{lem:canonical-torsion}
Let \(E^\bullet\) be an injective resolution of \(\omega\) in the category of graded
$R$-bimodules, and set \(C^\bullet:=\Gamma_R(E^\bullet)\).
The terms of \(E^\bullet\) are injective as graded right $R$-modules. Moreover, $H^j(C^\bullet)=0$ for \(j\ne b\) and there is an isomorphism of graded \(R\)-bimodules
\(\theta:H^b(C^\bullet)\to R'\).

Let \(C_{\le b}^\bullet=\tau_{\le b}C^\bullet\) be the good truncation of $C^{\bullet}$ at cohomological
degree \(b\). Then the maps
\[
  C^\bullet \xleftarrow{\ \iota\ } C_{\le b}^\bullet
     \xrightarrow{\ q\ } R'[-b]
\]
are quasi-isomorphisms of complexes of graded \(R\)-bimodules.
Here \(\iota\) is the inclusion, and \(q\) is given in degree \(b\)
by \(q^b(x)=\theta([x])\) for \(x\in\ker d_C^b\).
\end{lemma}

\begin{proof}
Restriction from graded $R$-bimodules to graded right \(R\)-modules has the exact left adjoint
\(R\otimes_\kk-\), so it preserves injectives by
\cite[Proposition~2.3.10]{Weibel}. Thus \(E^\bullet\) is an injective resolution of \(\omega\) as a
graded right \(R\)-module and \(H_R^j(\omega)=H^j(C^\bullet)\). Set \(F^\bullet:={}_{\nu^{-1}}E^\bullet(a)\). Since
\(\omega={}_\nu R_1(-a)\) and left twisting and internal shifting
are exact autoequivalences of graded \(R\)-bimodules,
\(F^\bullet\) is an injective bimodule resolution of \(R\). We have \(E^\bullet={}_\nu F^\bullet(-a)\). The torsion condition
\(xR_{\ge n}=0\) for some \(n\) depends only on the right action,
so termwise we obtain $\Gamma_R(E^\bullet)={}_\nu\Gamma_R(F^\bullet)(-a)$.
Taking cohomology gives the graded bimodule isomorphism $H^j(C^\bullet)\cong{}_\nu H_R^j(R)(-a)$.

By \eqref{eq:dualizing}, $H^j(C^\bullet)$ vanishes for \(j\ne b\), and
\(H^b(C^\bullet)\cong{}_\nu\omega'(-a)\). Since \(H^j(C^\bullet)=0\) for \(j\ne b\), the inclusion
\(\iota:C_{\le b}^\bullet\rightarrow C^\bullet\) and the projection
\(C_{\le b}^\bullet\to H^b(C^\bullet)[-b]\) are quasi-isomorphisms of complexes of graded \(R\)-bimodules. Graded duality reverses the internal shift and turns the left twist
by \(\nu\) into a right twist by \(\nu\).
Thus
\(\omega'\cong R'_\nu(a)\), and hence
\({}_\nu\omega'(-a)\cong{}_\nu R'_\nu\) as graded \(R\)-bimodules. Moreover, the map $T\colon {}_\nu R'_\nu\rightarrow R'$,
  $\varphi\mapsto\varphi\nu$,
is graded and invertible because \(\nu\) is a graded automorphism and it is a $R$-bimodule map since $T(r\cdot\varphi\cdot s)(x)=\varphi\bigl(\nu(s)\nu(x)\nu(r)\bigr)
 =T(\varphi)(sxr)
 =(r\cdot T(\varphi)\cdot s)(x)$.
Therefore, we get \(H^b(C^\bullet)\cong R'\) as graded $R$-bimodules. Composing the projection \(C_{\le b}^\bullet\to H^b(C^\bullet)[-b]\) with \(H^b(C^\bullet)[-b]\cong R'[-b]\)
gives the second quasi-isomorphism $q$ in the statement.
\end{proof}

\begin{lemma}\label[lemma]{lem:torsion-model}
Fix \(E^\bullet\) as in \cref{lem:canonical-torsion}.
For every bounded complex \(P^\bullet\) of finitely generated graded
projective right $R$-modules, there is a right \(R\)-linear
quasi-isomorphism
\[
\gamma_P:\Gamma_R(P^\bullet\otimes_RE^\bullet)\longrightarrow(P^\bullet\otimes_RR')[-b].
\]
\end{lemma}

\begin{proof}
Set \(C^\bullet:=\Gamma_R(E^\bullet)\). Since \(P^\bullet\) is a bounded complex of projective right
\(R\)-modules, tensoring the two maps in
\cref{lem:canonical-torsion} with \(P^\bullet\) gives
quasi-isomorphisms
\[
  P^\bullet\otimes_R C^\bullet
  \xleftarrow{\,1\otimes\iota\,}
  P^\bullet\otimes_R C_{\le b}^\bullet
  \xrightarrow{\,1\otimes q\,}
  P^\bullet\otimes_R(R'[-b]).
\] 
Moreover, we have $\Gamma_R(P^\bullet\otimes_RE^\bullet)\cong P^\bullet\otimes_RC^\bullet$. This identity holds for shifts of \(R\), finite sums and their direct
summands, hence for each term of the total complex. 

For every graded right \(R\)-module \(M\), evaluation at \(1_R\) gives
\(\Hom_{\GrR R}(M,R')\cong\Hom_\kk(M_0,\kk)\), so \(R'\) is
injective as a graded right \(R\)-module. Each \(P^j\) is a direct
summand of a finite graded free module. Tensoring the splitting
with \(R'\) exhibits \(P^j\otimes_R R'\) as a direct summand of a
finite sum of shifts of \(R'\). Hence the target \(D_P^\bullet:=(P^\bullet\otimes_R R')[-b]\) is a bounded
complex of graded injective right \(R\)-modules. 

Set \(u:=1\otimes\iota\) and \(v:=\sigma(1\otimes q)\), where
\(\sigma\colon P^\bullet\otimes_R(R'[-b])\xrightarrow{\sim}D_P^\bullet\)
is the tensor--shift isomorphism. Since \(u\) is a quasi-isomorphism and \(D_P^\bullet\) is a bounded
complex of graded injective right \(R\)-modules,
\cite[Lemma~13.18.6(1)]{Stacks}, applied for the category \(\GrR R\), gives a chain map
\(g\colon P^\bullet\otimes_R C^\bullet\to D_P^\bullet\)
such that \(gu\) is homotopic to \(v\). Hence $H^j(g)=H^j(v)H^j(u)^{-1}$
for every \(j\). Since \(v\) is a quasi-isomorphism, so is \(g\).
Via the identification
\(P^\bullet\otimes_R C^\bullet\cong
\Gamma_R(P^\bullet\otimes_R E^\bullet)\),
the map \(g\) gives the required \(\gamma_P\).
\end{proof}

To construct the complex of left \(Q\)-modules required in
\cref{lem:factorization}, we will use the graded dual of a torsion
complex of right \(Q\)-modules. We first compare local cohomology
over \(Q\) and over \(R\).

\begin{proposition}\label[proposition]{prop:torsion-known}
For every graded right \(Q\)-module \(M\), we have
\(\Gamma_Q(M)=\Gamma_R(M)\) after restriction to \(R\).
Every graded injective right \(Q\)-module is \(\Gamma_R\)-acyclic. As a consequence, for every graded right \(Q\)-module \(M\) and every
\(j\geq 0\), there is a natural isomorphism
\[
  H_Q^j(M)\cong H_R^j(M)
\]
of graded right \(R\)-modules, where \(H_Q^j(M)\) is viewed as an
\(R\)-module via the quotient map \(R\to Q\).
\end{proposition}

\begin{proof}
Since \(\pi(R_{\ge n})=Q_{\ge n}\), the two torsion functors agree
on graded right \(Q\)-modules. As \({}_RQ\) is cyclic, the comparison
of local cohomology follows from \cite[Proposition~2.8]{LSW}
applied to \(\pi\). Taking \(M\) injective over \(Q\) gives
the acyclicity assertion.
\end{proof}

\begin{proposition}\label[proposition]{prop:quotient-model}
Let \(J\) be a homogeneous two-sided ideal with \(\nu(J)=J\), and suppose \(Q_R\) is graded-perfect.
For a bounded finitely generated projective resolution
\(P^\bullet\to Q\), there is a left \(R\)-linear quasi-isomorphism
\[
\alpha:\uHom_R(P^\bullet,R)\longrightarrow Y^\bullet,
\]
where \(Y^\bullet\) is a complex of graded left \(Q\)-modules.
\end{proposition}

\begin{proof}
If \(Q=0\), the complex \(\uHom_R(P^\bullet,R)\) is acyclic, and we can take \(Y^\bullet=0\).
Assume \(Q\ne 0\) and set \(W:=Q\otimes_R\omega\). Since
\(\omega={}_\nu R_1(-a)\), we have an isomorphism of graded
\(Q\)-\(R\)-bimodules
\[
W\xrightarrow{\sim}Q_{\nu^{-1}}(-a),\qquad
  q\otimes_{R} x\longmapsto q\,\pi(\nu^{-1}(x)),
\]
where the right \(R\)-action on \(Q_{\nu^{-1}}(-a)\) is
\(y\cdot r=y\,\pi(\nu^{-1}(r))\). The balancing relation
\(q\pi(r)\otimes_{R} x=q\otimes_{R}\nu(r)x\) makes the map well defined
and gives its inverse \(y\mapsto y\otimes_{R} 1_R\). Since \(\nu^{-1}(J)=J\), we have \(WJ=0\), so \(W\) is a graded
right \(Q\)-module. We choose an injective resolution \(W\to L^\bullet\)
over \(Q\). Consider \(P^\bullet\otimes_RE^\bullet\), with
\(E^\bullet\) as in \cref{lem:canonical-torsion}.
There are quasi-isomorphisms
\[
u:P^\bullet\otimes_R\omega\longrightarrow W\longrightarrow L^\bullet,\qquad v:P^\bullet\otimes_R\omega\longrightarrow P^\bullet\otimes_RE^\bullet.
\]
Here \(\omega\) is free on the left, and tensoring with \(P^\bullet\)
preserves quasi-isomorphisms. Since \(P^\bullet\) is bounded, the complex \(P^\bullet\otimes_RE^\bullet\) is bounded below. Each \(P^p\) is a direct
summand of a finite graded free module, so \(P^p\otimes_R E^q\) is
a direct summand of a finite sum of internal shifts of \(E^q\).
By \cref{lem:canonical-torsion}, \(E^q\) is injective as a graded
right \(R\)-module. Thus each \(P^p\otimes_R E^q\) is graded injective right $R$-module, and so \(P^\bullet\otimes_RE^\bullet\) is a complex of
graded injectives. 

Regard \(L^\bullet\) as a complex of graded right \(R\)-modules via \(\pi\). By \cite[Lemma~13.18.6(1)]{Stacks}, applied for the category \(\GrR R\), there is
a chain map \(f\colon L^\bullet\to P^\bullet\otimes_R E^\bullet\)
such that \(fu\) is homotopic to \(v\). 
Since \(u\) and \(v\) are quasi-isomorphisms, so is \(f\).

By \cref{prop:torsion-known}, the terms of \(L^\bullet\) are
\(\Gamma_R\)-acyclic and
\(\Gamma_R(L^\bullet)=\Gamma_Q(L^\bullet)\).
The terms of \(P^\bullet\otimes_RE^\bullet\) are graded injective over \(R\), hence
\(\Gamma_R\)-acyclic. Since both complexes are bounded below,
\(\Gamma_R(f)\) is a quasi-isomorphism by
\cite[Lemma~13.16.7]{Stacks}. Composing with the map \(\gamma_P\)
from \cref{lem:torsion-model} gives the right \(R\)-linear
quasi-isomorphism
\[
  \Gamma_Q(L^\bullet)
  \xrightarrow{\ \gamma_P\Gamma_R(f)\ }
  (P^\bullet\otimes_R R')[-b].
\]
Dualize and shift by \(-b\). 
Local finiteness gives \(R''=R\),
and finite projectivity identifies
\((P^\bullet\otimes_RR')'\) with
\(\uHom_R(P^\bullet,R)\), using the cohomological signs of \cref{sec:prelim}. By exactness of graded duality in each internal degree, this yields
a left \(R\)-linear quasi-isomorphism 
\[
  \alpha\colon \uHom_R(P^\bullet,R)\longrightarrow
  (\Gamma_Q(L^\bullet))'[-b]=:Y^\bullet.
\]
The right \(Q\)-action on \(\Gamma_Q(L^\bullet)\) makes \(Y^\bullet\)
a complex of graded left \(Q\)-modules.
\end{proof}

\Cref{prop:quotient-model} gives a chain-level form of local duality
for the graded-perfect quotient \(Q\)
(cf.~\cite[Theorem~5.1]{VdB} and \cite[Theorem~2.16]{LW}).
Compare also the duality theorem of Yekutieli and Zhang for finite
homomorphisms of connected graded algebras
\cite[Theorem~4.16 and Corollary~4.17(1)]{YZ}.
Our construction requires no connectedness assumption and provides
the quasi-isomorphism needed in \cref{lem:factorization}.  Finally, we obtain the main result of this section.

\begin{theorem}\label[theorem]{thm:split}
Let \(R\) be a two-sided noetherian, locally finite, nonnegatively
graded algebra satisfying \eqref{eq:dualizing}. Let \(J\) be a homogeneous two-sided ideal
with \(\nu(J)=J\), and suppose that \(Q:=R/J\) is graded-perfect as a
right \(R\)-module. For every \(i\geq0\), postcomposition with \(\pi:R\to Q\) induces a split monomorphism 
\begin{equation}\label{eq:split}
\pi_*:\uExt_R^i(Q,R)\longrightarrow\uExt_R^i(Q,Q)
\end{equation}
of graded left \(R\)-modules.
\end{theorem}

\begin{proof}
Choose a bounded resolution of \(Q_R\) by finitely generated graded
projectives. The quasi-isomorphism of \cref{prop:quotient-model}
satisfies the hypotheses of \cref{lem:factorization}, which yields
\eqref{eq:split} and its retraction.
\end{proof}

\begin{remark}\label[remark]{rem:commutative}
For a commutative graded algebra \(R\), the splitting follows directly
from \cref{lem:factorization} whenever \(Q\) is graded-perfect.
Indeed, for an injective resolution \(R\to E^\bullet\), the complex
\(Y^\bullet:=\uHom_R(Q,E^\bullet)\) consists of \(Q\)-modules.
Both \(\uHom_R(P^\bullet,R)\) and \(Y^\bullet\) map quasi-isomorphically to
\(\uHom_R(P^\bullet,E^\bullet)\). Since \(\uHom_R(P^\bullet,R)\) is a bounded
complex of projectives, the projective comparison lemma
\cite[Lemma~13.19.6]{Stacks} gives a quasi-isomorphism
\(\alpha:\uHom_R(P^\bullet,R)\to Y^\bullet\).
For a noncommutative ring, precomposition makes
\(\uHom_R(Q,E^\bullet)\) a right \(Q\)-module, whereas the
factorization requires annihilation by \(J\) on the coefficient
side, on the left. \Cref{prop:quotient-model} establishes that condition
using local cohomology and \(\nu(J)=J\).
The example in \cref{ex:reflection} shows why the stability condition
matters.
\end{remark}

\section{The ideal generated by the integral and the two Ext groups}\label{sec:integral}

To prove the Auslander isomorphism, we apply the split monomorphism \(\pi_*\) in \cref{thm:split} to the quotient of \(A\#H\) by the ideal generated by the integral of $H$.

\subsection{Properties of the smash product}

In this subsection, \(A\) is a noetherian connected graded algebra,
and \(H\) is a finite-dimensional semisimple Hopf algebra acting on
\(A\) as a graded left module algebra. Set \(R:=A\#H\) and let \(t\) be the normalized integral of \(H\).
Since \(t^2=t\), the element \(e:=1\#t\) is a degree-zero idempotent.
Set \(I:=ReR\) and \(Q:=R/I\).

\begin{lemma}\label[lemma]{lem:smash-basic}
The algebra \(R\) is noetherian, locally finite and nonnegatively
graded, with \(R_0=H\), and is finite free over \(A\) on both sides.
Every right \(R\)-module that is projective over \(A\) is projective
over \(R\).
\end{lemma}

\begin{proof}
Since \(A_0=\kk\), the graded Jacobson radical of \(A\) is
\(A_{\geq1}\). The quotient map \(A\to A/A_{\geq1}\cong\kk\)
has finitely generated kernel by right noetherianity of $A$. Thus \(\kk\)
is finitely presented as a right \(A\)-module, and \(A\) is locally
finite by \cite[Lemma~2.3]{RR}. It follows that \(R\) is locally finite since
\(R_n=A_n\otimes_\kk H\) and $H$ is finite-dimensional. Left multiplication by \(a\#1\) sends \(b\otimes h\) to
\(ab\otimes h\), thus \(R\) is free as a left \(A\)-module of rank
\(\dim_\kk H\). Since $H$ has bijective antipode, \cite[Lemma~2.1]{RRZ} tells us that $A\#H$ is isomorphic to $H\#A$ as an algebra and as a right $A$-module; this proves right freeness of $R$ over $A$. Since \(A\) is left and right noetherian and \(R\) is finite free
over \(A\) on both sides, the modules \({}_A R\) and \(R_A\) are noetherian. Every left ideal of \(R\) is a submodule of \({}_A R\),
and every right ideal is a submodule of \(R_A\). Thus \(R\) is left and right noetherian. 

Since \(\eps_H(t)=1\), the extension \(A\subseteq R\) is separable
by \cite[Proposition~2.3]{Lomp2004}. The projectivity assertion
follows from \cite[Section~2.6, first paragraph]{Lomp2004},
applied to the opposite extension \(A^\op\subseteq R^\op\).
\end{proof}

We use a balanced dualizing complex to compare the left and right
local cohomology of \(R\).

The right \emph{\(\chi\)-condition} requires
\(\dim_\kk\uExt_R^i(R/\mathfrak m_R,M)<\infty\) for all \(i\geq0\)
and all finitely generated \(M\in\GrR R\). We say that \(R\) satisfies the left \(\chi\)-condition if
\(R^\op\) satisfies the right \(\chi\)-condition \cite[Definition~2.17 and the following paragraph]{LW}.

\begin{lemma}\label[lemma]{lem:smash-balanced}
If \(A\) is AS-Gorenstein, then \(R\) admits a balanced dualizing
complex.
\end{lemma}

\begin{proof}
As shown in the proof of \cref{lem:smash-basic}, \(A\) is locally
finite and then commonly graded.
Since \(A\) is also noetherian and AS-Gorenstein,
\cite[Corollary~4.13]{LW} gives the \(\chi\)-condition and finite
local cohomological dimension on both sides. By \cref{lem:smash-basic}, \(R\) is finite free over \(A\) on both sides.
Let \(M\in\GrR R\) be finitely generated.
Since \(R/\mathfrak m_R\cong\kk\otimes_A R\) and \({}_A R\)
is free, graded adjunction gives $\uExt_R^i(R/\mathfrak m_R,M)\cong\uExt_A^i(\kk,M_A)$ for $i\geq 0$. Since \(R_A\) is finitely generated, so is \(M_A\). Thus the
right \(\chi\)-condition for \(A\) implies the right
\(\chi\)-condition for \(R\). The same argument applied to
\(A^\op\to R^\op\) gives the left \(\chi\)-condition.

Since \({}_A R\) is finitely generated, \cite[Proposition~2.8]{LSW}
applied to \(A\to R\) gives $\bigl(\mathrm R\Gamma_R(M)\bigr)_A \simeq \mathrm R\Gamma_A(M_A)$ for every graded right \(R\)-module \(M\). Taking cohomology in
degree \(j\) gives
\(\bigl(H_R^j(M)\bigr)_A\cong H_A^j(M_A)\) for every \(j\geq0\). For graded left \(R\)-modules, apply the same proposition to
\(A^\op\to R^\op\), using finite generation of \(R_A\).
Since \(R\) satisfies the \(\chi\)-condition on both sides and both torsion functors
have finite cohomological dimension, \cite[Theorem~2.21]{LW} gives a
balanced dualizing complex \(D_R\) with
\begin{equation}\label{eq:balanced}
  D_R\simeq\bigl(\mathrm R\Gamma_R(R)\bigr)'
     \simeq\bigl(\mathrm R\Gamma_{R^\op}(R)\bigr)'
\end{equation}
as complexes of graded \(R\)-bimodules.
\end{proof}

\begin{lemma}\label[lemma]{lem:smash-lc}
Suppose that \(A\) is AS-Gorenstein of dimension \(d\) and index
\(\ell\). Then \(R\) satisfies
\eqref{eq:dualizing} with \(b=d\), \(a=\ell\), and the graded automorphism \(\nu\) given by
\eqref{eq:nakayama-smash}.
\end{lemma}

\begin{proof}
As in the proof of \cref{lem:smash-balanced}, \(A\) satisfies the \(\chi\)-condition and has finite local cohomological dimension on both sides. Its balanced
dualizing complex is \({}_{\mu_A}A_1(-\ell)[d]\) by
\cite[Lemma~1.6]{KKZ}, with \(\mu_A\) as in \cref{subsec:balanced}. Thus \(A\) is generalized AS-Gorenstein
in the sense of \cite[Definition~3.3]{RRZ} (see also \cite[Remark~3.10(1)]{CKWZII}). By \cite[Lemma~3.2(b)]{RRZ}, applied to the regular \(A\)-bimodule
with its given \(H\)-action, we have
\[
  H_{R^\op}^j(R)\cong H_{A^\op}^j(A)\#H.
\]
Since \(A\) is AS-Gorenstein of dimension \(d\), its left local
cohomology is concentrated in degree \(d\) as recalled in \cref{subsec:balanced}.
The displayed isomorphism therefore gives \(H_{R^\op}^j(R)=0\)
for \(j\ne d\). Under the isomorphism \(Y:=(H_{A^\op}^d(A))'
\cong{}_{\mu_A}A_1(-\ell)\) from \cref{subsec:balanced}, the
element \(y\) corresponding to \(1_A\) generates \(Y\) on both sides.
Since \(A_0=\kk\), the lowest nonzero homogeneous component of \(Y\)
is \(Y_\ell=\kk y\). The graded \(H\)-action preserves this line. Thus
\cite[Theorem~4.1(a,b)]{RRZ} gives an isomorphism
\[
  \bigl(H_{R^\op}^d(R)\bigr)'\cong{}_\nu R_1(-\ell)
\]
of graded \(R\)-bimodules, where the Nakayama automorphism \(\nu\)
of \(R\) is given by
\begin{equation}\label{eq:nakayama-smash}
  \nu(x\#h)=\mu_A(x)\#
  \bigl(\Xi^{\mathrm l}_{\hdet_A}\mu_H\bigr)(h)
  \qquad x\in A,\ h\in H.
\end{equation}
Here \(\mu_H\) is characterized by
\(\lambda(xy)=\lambda(\mu_H(y)x)\), for all \(x,y\in H\), for a nonzero left integral
\(\lambda\in H^*\), with the convention of \cite[Lemma~2.6 and the discussion preceding
Lemma~3.12]{RRZ}. For a character
\(\chi:H\to\kk\), its left winding automorphism is
\(\Xi^{\mathrm l}_{\chi}(h)=\sum\chi(h_{(1)})h_{(2)}\), and the character \(\hdet_A\) is the one in \cref{def:hdet}, see \cite[Remark~3.8]{RRZ}.

To obtain the right-sided statement, use the balanced dualizing
complex from \cref{lem:smash-balanced}. Taking cohomology in degree \(-j\) in \eqref{eq:balanced} and
using the exactness of graded duality gives $\bigl(H_R^j(R)\bigr)' \cong \bigl(H_{R^\op}^j(R)\bigr)'$ as graded \(R\)-bimodules. The left-sided calculation done above therefore gives
\[
H_R^j(R)=0\quad \text{for}\ j\ne d\quad \text{and}
\quad \bigl(H_R^d(R)\bigr)'\cong {}_\nu R_1(-\ell).
\]
Since this graded dual is locally finite, each homogeneous component
of \(H_R^d(R)\) is finite-dimensional. Graded biduality then gives
\(H_R^d(R)\cong({}_\nu R_1(-\ell))'\), as required in
\eqref{eq:dualizing} with $b=d$, $a=\ell$ and $\nu$ defined as in \eqref{eq:nakayama-smash}.
\end{proof}

\begin{lemma}\label[lemma]{lem:stable}
Suppose that \(A\) is AS-Gorenstein. For the Nakayama automorphism \(\nu\) given by
\eqref{eq:nakayama-smash}, we have
\[
  \hdet_A=\eps_H\quad\Longleftrightarrow\quad
  \nu(e)=e\quad\Longleftrightarrow\quad\nu(I)=I .
\]
The latter equality is independent of the choice of
Nakayama automorphism satisfying \eqref{eq:dualizing}.
\end{lemma}

\begin{proof}
Since \(t\) is central, we have
\(\lambda(\mu_H(t)x)=\lambda(xt)=\lambda(tx)\)
for every \(x\in H\). Nondegeneracy of the Frobenius form
therefore gives \(\mu_H(t)=t\).

Assume that \(\hdet_A=\eps_H\). The counit identity
\(\sum\eps_H(h_{(1)})h_{(2)}=h\) gives
\(\Xi^{\mathrm l}_{\hdet_A}=\operatorname{id}_H\).
Equation~\eqref{eq:nakayama-smash} then gives
\(\nu(e)=1\#\mu_H(t)=e\), and so \(\nu(I)=I\).

Conversely, assume \(\nu(I)=I\). Since \(R\) is
nonnegatively graded and \(R_0=H\), we have \(I_0=HeH=\kk e\). Since \(\nu\) is graded and \(\nu(I)=I\), we have
\(\nu(e)=ce\) for some \(c\in\kk^\times\).
The identity \(\nu(e)^2=\nu(e)\) gives \(c^2=c\), so \(c=1\)
and \(\nu(e)=e\). Equation~\eqref{eq:nakayama-smash} and \(\mu_H(t)=t\) give \(\Xi^{\mathrm l}_{\hdet_A}(t)=t\).
Applying the
counit gives \(\hdet_A(t)=\eps_H(t)=1\). Applying \(\hdet_A\) to
\(ht=\eps_H(h)t\) then gives \(\hdet_A(h)=\eps_H(h)\) for every
\(h\in H\).

Two such Nakayama automorphisms differ by conjugation by a unit of
degree zero \cite[Lemma~1.7(c,d)]{RRZ}. Every two-sided ideal is
invariant under inner automorphisms, so \(\nu(I)=I\) is independent
of this choice.
\end{proof}

The reflection action below shows that the coefficient map
\(\pi_*\) in \eqref{eq:split} can have a nonzero kernel in
cohomological degree \(1\) when \(\nu(I)\ne I\).

\begin{example}\label[example]{ex:reflection}
Assume \(\operatorname{char}\kk\ne2\).
Let \(A:=\kk[x]\) and \(H:=\kk C_2\), with \(g\cdot x=-x\). Here we have $\hdet_A(g)=-1$. In \(R=A\#\kk C_2\)
define \(e:=(1+g)/2\) and \(f:=1-e\). Here \(Q=\kk f\) in degree zero,
\(fx=xe\), and \(Q_R\) has the resolution
\[
 0\longrightarrow eR(-1)\xrightarrow{u\mapsto xu} fR
        \longrightarrow Q\longrightarrow0.
\]
Indeed \(fR_{\geq1}=xeR\), and multiplication by \(x\) is injective.
It follows that
\[
 \uExt^1_R(Q,R)\cong(Re/Rxe)(1)\ne0,
 \qquad \uExt^1_R(Q,Q)=0.
\]
The first quotient contains the nonzero class of \(e\).
The Nakayama automorphism interchanges \(e\) and \(f\), since
\(\mu_H\) is the identity and
\(\Xi^{\rm l}_{\hdet_A}(g)=-g\).
Thus \(I\) fails the stability hypothesis of \cref{thm:split}.
Since \(A^H=\kk[x^2]\), the elements \(1,x\) form a basis of \(A\)
as a right \(A^H\)-module. Let \(T\) be the \(A^H\)-linear
endomorphism given by \(T(1)=0\) and \(T(x)=1\).
For every \(a,b\in A\),
\[
  \Phi(a\#1+b\#g)(x)=ax+b(g\cdot x)=x(a-b)\in xA.
\]
Since \(T(x)=1\), the map \(T\) lies outside the image of \(\Phi\). Now let \(G\) be generated by \(g=\operatorname{diag}(\mathrm i,\mathrm i)\)
acting on \(S=\mathbb C[x,y]\). We have \(\hdet_S(g)=\det(g)=-1\).
Every nonidentity element of \(G\) acts on \(S_1\) by a scalar
different from \(1\), so \(G\) contains no pseudoreflections and the
Auslander map is an isomorphism \cite[Theorem~3.2]{IT}.
\end{example}

\begin{lemma}\label[lemma]{lem:perfect}
A finitely generated graded right \(R\)-module \(M\) is
graded-perfect if and only if its restriction \(M_A\) has finite
projective dimension. In particular, \(Q_R\) is graded-perfect when
\(A\) has finite global dimension.
\end{lemma}

\begin{proof}
A bounded projective resolution over \(R\) restricts to one over
\(A\), since \(R_A\) is free by \cref{lem:smash-basic}. Conversely, suppose
\(g=\operatorname{pd}_A M<\infty\). Right noetherianity of $R$ gives a
graded free resolution of \(M\) with finitely generated terms and
syzygies. Since \(R_A\) is free, restriction to \(A\) gives a projective
resolution of \(M_A\). Since \(\operatorname{pd}_A M=g\),
its \(g\)-th syzygy is projective over \(A\) by
\cite[Lemma~4.1.6]{Weibel}.

By \cref{lem:smash-basic}, the \(g\)-th syzygy is projective over
\(R\). Truncating at this syzygy, with \(M\) itself as the zeroth
syzygy, gives a bounded resolution by finitely generated projective
right \(R\)-modules. Thus \(M\) is graded-perfect by
\cite[Lemma~2.4(1)]{RR}, applied to \(R^\op\).
\end{proof}

The following examples show that in infinite global dimension,
injectivity and surjectivity of the Auslander map can fail separately
under the remaining hypotheses of \cref{thm:auslander}.

\begin{example}
\label[example]{rem:gorenstein}
In each case, set \(B:=A^G\) and let \(\Phi\) be the map in
\eqref{eq:phi} for \(H:=\kk G\).

\begin{enumerate}
\item \textit{Surjectivity with nonzero kernel.}
Assume \(\operatorname{char}\kk\ne 2\). Let
\(A:=\kk[x,y]/(x^2,y^2)\), with \(x,y\) in degree one, and let
\(G:=C_2=\langle g\rangle\) act by exchanging \(x\) and \(y\). This is a noetherian connected
graded AS-Gorenstein algebra of dimension zero, since it is a local
Frobenius algebra. Its homological
determinant is trivial, since the lowest component of \(A'\) is
spanned by the dual of \(xy\), which \(G\) fixes.

Define \(u:=x+y\) and \(d:=x-y\). Then \(B\cong\kk[u]/(u^3)\) and
\(A_B=B\oplus\kk d\), with \(ud=0\). The four matrix entries of \(\End_B(A_B)\) have
respective dimensions \(3,1,1,1\), so
\(\dim_\kk\End_B(A_B)=6<8=\dim_\kk(A\#\kk G)\). Evaluating \(\Phi(a\#1+b\#g)\) on the
\(B\)-module generators \(1,d\) shows that it vanishes precisely when
\(b=-a\) and \(ad=0\). Since
\(\operatorname{ann}_A(d)=\kk u\oplus\kk xy\), the kernel has
dimension \(2\). Thus \(\Phi\) has rank \(8-2=6\) and is surjective.

\item \textit{Injectivity with nonzero cokernel.}
Take \(\kk:=\mathbb C\) and \(A:=\mathbb C[t^2,t^5]\), graded by the
exponent of \(t\). Let \(G:=C_3=\langle g\rangle\) act by
\(g\cdot t^m=q^mt^m\) for \(t^m\in A\), where \(q\) is a primitive
cube root of unity. With \(x=t^2\) and \(y=t^5\), we have the graded presentation
\(A\cong\mathbb C[x,y]/(y^2-x^5)\), where \(\deg x=2\) and
\(\deg y=5\). The relation \(y^2-x^5\) is a homogeneous
nonzerodivisor of degree \(10\) in the AS-regular polynomial ring
\(\mathbb C[x,y]\). Hence \(A\) is AS-Gorenstein by
\cite[Theorem~1.2(1)]{JiZ}.
The quotient formula of \cite[Proposition~2.4]{JiZ}, applied first
to \(x\) in \(\mathbb C[x,y]\) and then to \(y\) in \(\mathbb C[x,y]/(x)\), gives
\(\hdet_{\mathbb C[x,y]}(g)=q^{2+5}\). Since \(g\) acts on \(y^2-x^5\) by
\(q^{10}\), the same formula gives \(\hdet_A(g)=q^{-3}=1\).

For each \(\lambda^3=1\), the idempotent
\(e_\lambda=\frac13\sum_{j=0}^2\lambda^{-j}g^j\) acts as the
projection \(\pi_\lambda\) onto the \(\lambda\)-eigenspace.
If \(\sum_\lambda a_\lambda\#e_\lambda\) lies in the kernel,
evaluation on \(1,t^4,t^2\) gives
\(a_1=0\), \(a_qt^4=0\), and \(a_{q^2}t^2=0\). Since \(A\) is a
domain, all three coefficients vanish and $\Phi$ is injective.

The \(q\)-eigenspace is \(t^4\mathbb C[t^3]\). Hence
\(t^{-2}\pi_q\) is a \(B\)-linear endomorphism of \(A\) of degree
\(-2\), with image \(t^2\mathbb C[t^3]\subseteq A\). It lies outside
the image of \(\Phi\), whose source is nonnegatively graded.
\end{enumerate}

Both actions are faithful and both group algebras are semisimple.
The local rings at \((x,y)\) have embedding dimension \(2\) and
Krull dimensions \(0\) and \(1\), respectively. Thus both algebras
have infinite global dimension by localization and
\cite[Proposition~10.110.5]{Stacks}. Since \(\Phi\) fails to be an
isomorphism in each case, \cref{cor:relative} also gives
\(\operatorname{pd}_A Q=\infty\).
\end{example}

\subsection{Elementary vanishings}

We will use the split monomorphisms \(\pi_*\) of \cref{thm:split}
in cohomological degrees \(0\) and \(1\). In degree one, the
idempotence of \(I\) gives \(\uExt_R^1(Q,Q)=0\). In degree zero,
inner faithfulness enters the argument with the annihilator of \(I\). 

First, we prove the following lemma which is purely ring-theoretic.

\begin{lemma}\label[lemma]{lem:idempotent-ext}
Let \(S\) be a graded algebra, \(J\) a homogeneous two-sided ideal
with \(J^2=J\), and \(F:=S/J\). For every graded right \(F\)-module
\(N\), we have
\[
 \uExt^1_S(F,N)=0.
\]
\end{lemma}

\begin{proof}
For any homogeneous right \(S\)-linear map \(f\colon J\to N\)
and any \(x,y\in J\), we have \(f(xy)=f(x)y=0\), since \(NJ=0\).
Thus \(f\) vanishes on \(J^2=J\), hence we obtain
\(\uHom_S(J,N)=0\). Since \(S_S\) is graded free, the short exact sequence
\(0\to J\to S\to F\to0\) gives an exact sequence
\[
  \uHom_S(S,N)\longrightarrow\uHom_S(J,N)
  \longrightarrow\uExt^1_S(F,N)\longrightarrow0
\]
(cf.~\cite[proof of Theorem~3.4.3]{Weibel}, applied degree by degree).
Since \(\uHom_S(J,N)=0\), we obtain \(\uExt^1_S(F,N)=0\).
\end{proof}

Li and Zhu use tensor powers of an \(H\)-stable generating subspace
of \(A\) to rule out nontrivial central idempotents in \(A\#H\)
\cite[Lemma~4.5 and proof of Theorem~4.7]{LZ}. For the idempotent
\(p\) in \cref{lem:annihilator}, the induction below uses
\(\eps_H(p)=0\) and the relation \(pR(1-p)=0\). 

\begin{lemma}\label[lemma]{lem:tensor-idempotent}
Let \(H\) be a finite-dimensional Hopf algebra and \(A\) an
inner-faithful left \(H\)-module algebra. Set \(R:=A\#H\) and write
\(h\) for \(1\#h\) in products in \(R\). If \(p\in H\) satisfies
\[
 p^2=p,\qquad \eps_H(p)=0,\qquad pR(1-p)=0,
\]
then \(p=0\).
\end{lemma}

\begin{proof}
For every left \(H\)-module \(X\), the map
\[
 R\otimes_H X\longrightarrow A\otimes_\kk X,
 \qquad(a\#h)\otimes_{H} x\longmapsto a\otimes hx
\]
is a left \(H\)-linear isomorphism, with diagonal action on the target. Its inverse is \(a\otimes x\mapsto (a\#1)\otimes_H x\). If \(pX=0\), then \(x=(1-p)x\), and
\[
 p(r\otimes_{H} x)=pr(1-p)\otimes_{H} x=0,
\]
since $pR(1-p)=0$; thus \(p(A\otimes_{\kk} X)=0\). The counit condition \(\eps_H(p)=0\) gives \(pA^{\otimes0}=0\).
Applying the preceding implication with \(X=A^{\otimes n}\),
we obtain \(pA^{\otimes(n+1)}=0\) whenever \(pA^{\otimes n}=0\).
Thus, by induction, \(p\) annihilates every positive tensor power of \(A\). Since \(A\) is an inner faithful left $H$-module and $H$ is finite-dimensional, \cite[Theorem~7(ii)]{PQ} gives
faithfulness of \(\bigoplus_{n\geq1}A^{\otimes n}\) as a left $H$-module, and then \(p=0\).
\end{proof}

\begin{lemma}\label[lemma]{lem:annihilator}
Let \(A\) be a connected graded algebra and \(H\) a finite-dimensional
semisimple Hopf algebra acting homogeneously and inner faithfully on $A$.
Set \(R:=A\#H\), \(e:=1\#t\), \(I:=ReR\), and \(Q:=R/I\).
If postcomposition with \(\pi:R\to Q\) gives a split monomorphism
\[
\uHom_R(Q,R)\longrightarrow\uEnd_R(Q)
\]
of graded left \(R\)-modules, then \(\uHom_R(Q,R)=0\).
\end{lemma}

\begin{proof}
For a graded right \(R\)-module \(N\), evaluation at \(1_Q\)
identifies \(\uHom_R(Q,N)\) with \(\{n\in N:nI=0\}\), with inverse
sending \(n\) to the map \(\bar a\mapsto na\). Taking \(N=R\) gives
the graded two-sided ideal \(K=\{r\in R:rI=0\}\) of $R$. Taking \(N=Q\)
gives \(Q\), since \(QI=0\). Under these graded left \(R\)-module
identifications, postcomposition with \(\pi\) becomes \(\pi|_K\).
Let \(\rho:Q\to K\) be a degree-zero left \(R\)-linear retraction,
and set \(p:=\rho(1_Q)\in K_0\subseteq R_0=H\).
For \(u\in K\), we have
\[
 u=\rho(\pi(u))=\rho(u1_Q)=u\rho(1_{Q})=up.
\]
Taking \(u=p\) gives \(p^2=p\). Since \(u=up\) for every \(u\in K\),
we have \(K\subseteq Rp\). Since \(p\in K\) and \(K\) is a left
ideal, \(Rp\subseteq K\) and then $K=Rp$. Since \(p\in K\) and \(K\) is a right ideal, \(pr\in K\) for
every \(r\in R\). Applying \(u=up\) to \(u=pr\) gives \(pr=prp\),
so \(pR(1-p)=0\).
Moreover \(pe=0\), since \(pI=0\). The identity
\(0=pt=\eps_H(p)t\), with \(t\ne0\), gives \(\eps_H(p)=0\).
Now \cref{lem:tensor-idempotent} implies \(p=0\), hence \(K=0\).
\end{proof}

The conclusion of \cref{lem:annihilator} can fail for a faithful
group action when \(A_0\ne\kk\), even if \(\pi|_K\) is a split
monomorphism of graded left \(R\)-modules, as the following example shows.

\begin{example}
\label[example]{ex:product}
Let \(S:=\mathbb C[x,y]\) with its standard grading and give
\(A:=S\times S\) the componentwise grading, so \(A_0:=\mathbb C^2\).
Let \(G:=C_2=\langle g\rangle\) act trivially on the first factor and
send \(x,y\) to \(-x,-y\) in the second. The action on \(A\) is
faithful. The actions on the two factors have trivial homological
determinant, since their matrices on \(S_1\) are \(I_2\) and
\(-I_2\) \cite[Example~3.9(a)]{RRZ}.

Set \(H:=\mathbb C G\), \(t:=(1+g)/2\), and use \(R,e,I,Q,K\) as in
\cref{lem:annihilator} and its proof. Put \(z=(1,0)\). Since \(z\)
is invariant and \(g\) acts trivially on \(zA\), the element $p=z\#\frac{1}{2}(1-g)$
is a nonzero central idempotent. The equality \(pe=0\) gives
\(pI=Ip=0\), so \(Rp\subseteq K\).

If \(r=a\#1+b\#g\in K\), then \(re=(a+b)\#t=0\), hence \(b=-a\).
For \(w=(0,x)\), we have \(g\cdot w=-w\), so
\(r(w\#1)e=2aw\#t=0\). Since \(S\) is a domain, this gives \(a=az\)
and \(r=2(a\#1)p\). Thus \(K=Rp\). The map $Q\rightarrow K$, $r+I\mapsto rp$ is well defined by \(Ip=0\) and is a graded left \(R\)-linear
retraction of \(\pi|_K\).

The retraction sends \(1_Q\) to \(p\in R_0\setminus(1_A\#H)\).
Moreover, for every \(v\in A\), $\Phi(p)(v)=\tfrac12 z(v-g\cdot v)=0$. Thus the Auslander map has nonzero kernel.
\end{example}

Inner faithfulness is necessary for injectivity of the Auslander
map even when all the other hypotheses of \cref{thm:auslander} hold.

\begin{remark}
Inner faithfulness is also necessary for
injectivity of \(\Phi\): if a nonzero Hopf ideal \(I'\) annihilates
\(A\), then \(\Phi(1\#h)=0\) for every \(h\in I'\). For instance, if \(C_2=\langle g\rangle\) acts
trivially on \(A=\mathbb C[x]\), then \(A^{C_2}=A\) and
\(\Phi(1\#(1-g))=0\), with \(1\#(1-g)\ne0\).
\Cref{cor:hopf-image} will determine the whole kernel of $\Phi$.
\end{remark}

\subsection{Proof of the main theorem}

We first identify the map to which Buchweitz's criterion \cite[Proposition~2.9]{Buch} applies, as in \cite[Section~1.2]{Zhu}. This identification only needs a semisimple Hopf action.

\begin{lemma}\label[lemma]{lem:corners}
Let a finite-dimensional semisimple Hopf algebra \(H\) act on a
unital algebra \(A\), and let \(t\) be its normalized integral. For \(R:=A\#H\), \(e:=1\#t\), and \(B:=A^H\),
there are identifications \(eRe\cong B\) and
\((Re)_{eRe}\cong A_B\). 

Under them, the left multiplication map $R\rightarrow\End_{eRe}((Re)_{eRe})$ corresponds to the ordinary
Auslander map
\begin{equation}\label{eq:newAuslander}
\Phi:R\longrightarrow\End_B(A_B),
  \qquad \Phi(a\#h)(x)=a(h\cdot x).
\end{equation}
\end{lemma}

\begin{proof}
Since \((a\#h)e=a\#ht=\eps_H(h)a\#t\), we have \(Re=A\#t\).
Moreover \(e(a\#t)=(t_{1}\cdot a)\#t_{2}t=(t\cdot a)\#t\), so \(eRe=B\#t\). For \(a\in A\) and \(b\in B\), we have \(e(b\#t)=b\#t\), so
\[
(a\#t)(b\#t)=(a\#1)e(b\#t)=(a\#1)(b\#t)=ab\#t.
\]
For \(a,b\in B\), the latter identity shows that the vector-space
isomorphism \(eRe\to B\), \(b\#t\mapsto b\), is multiplicative.
For \(a\in A\), it shows that \(Re\to A\), \(a\#t\mapsto a\),
carries right multiplication by \(b\#t\) to right multiplication
by \(b\). Finally,
\((a\#h)(x\#t)=a(h\cdot x)\#t\), thus left multiplication by \(a\#h\) corresponds to the map
\(x\mapsto a(h\cdot x)\). 
\end{proof}

The following consequence of Buchweitz's criterion reduces the
proof of \cref{thm:auslander} to the vanishing of
\(\Ext_R^i(Q,R)\) for \(i=0,1\), see also
\cite[Proposition~1.4]{Zhu}.
Chen, Li and Wu derive the criterion in the more general setting
of Morita contexts and explain how it applies to semisimple Hopf
actions in
\cite[Corollary~5.4 and the paragraph following its proof]{CLW}.

\begin{corollary}\label[corollary]{cor:Buccriterion}
The morphism \(\Phi\) as in \eqref{eq:newAuslander} is an isomorphism if and only if
\(\Hom_R(Q,R)=0\) and \(\Ext_R^1(Q,R)=0\).
\end{corollary}

\begin{proof}
By \cref{lem:corners}, the ordinary Auslander map \(\Phi\) defined as in \eqref{eq:newAuslander} identifies with
the left multiplication map \(R\to\End_{eRe}((Re)_{eRe})\).
The equivalence follows from Buchweitz's criterion
\cite[Proposition~2.9]{Buch}, applied to \(R\) and \(e\), with
\(Q=R/ReR\).
\end{proof}

We can now finally prove the main result of this paper, namely \cref{thm:auslander}. Set again \(R:=A\#H\), \(e:=1\#t\), \(I:=ReR\), and \(Q:=R/I\). 

\begin{proof}[Proof of \cref{thm:auslander}]
By \cref{lem:perfect}, the finite global dimension of \(A\)
implies that \(Q_R\) is graded-perfect. By \cref{lem:smash-basic,lem:smash-lc,lem:stable},
\cref{thm:split} applies to \(J=I\). Thus, for \(i\geq 0\), the quotient map \(\pi:R\to Q\) induces a
split monomorphism of graded left \(R\)-modules
\begin{equation}\label{eq:auslander-splitting}
\pi_*:\uExt_R^i(Q,R)\longrightarrow\uExt_R^i(Q,Q).
\end{equation}
Every generator \(rer'\) of \(I\) equals \((re)(er')\), so
\(I^2=I\). Thus \cref{lem:idempotent-ext} gives
\(\uExt^1_R(Q,Q)=0\). Its direct summand
\(\uExt^1_R(Q,R)\) therefore vanishes. Taking \(i=0\) in \eqref{eq:auslander-splitting}, we obtain a
split monomorphism $\uHom_R(Q,R)\longrightarrow\uEnd_R(Q)$ of graded left \(R\)-modules. By \cref{lem:annihilator}, this gives
\(\uHom_R(Q,R)=0\).

Since \(Q_R\) is graded-perfect, the natural maps
\[
  \uExt^i_R(Q,R)\longrightarrow \Ext^i_R(Q,R)
  \qquad i=0,1
\]
are isomorphisms of left $R$-modules by \cite[Lemma~2.4(2)]{RR}, applied to left
\(R^\op\)-modules.
The graded vanishings therefore give
\(\Hom_R(Q,R)=0\) and \(\Ext^1_R(Q,R)=0\). By \cref{cor:Buccriterion}, the morphism $\Phi$ as in \eqref{eq:newAuslander} is an isomorphism. For \(r\in R_n\), formula \eqref{eq:newAuslander} gives
\(\Phi(r)(A_m)\subseteq A_{m+n}\) for all \(m\). Thus \(\Phi\) is an
isomorphism of graded algebras.
\end{proof}

The proof of \cref{thm:auslander} uses finite global dimension
only to ensure that \(Q_R\) is graded-perfect. By \cref{lem:perfect}, the same argument
therefore applies whenever \(Q_A\) has finite projective dimension.

\begin{corollary}\label[corollary]{cor:relative}
Let \(A\) be a noetherian connected graded AS-Gorenstein algebra.
Suppose that a finite-dimensional semisimple Hopf algebra \(H\)
acts on \(A\) homogeneously and inner faithfully with
\(\hdet_A=\eps_H\). Let \(t\) be the normalized integral of \(H\),
and set \(R:=A\#H\), \(e:=1\#t\), and \(Q:=R/ReR\).
If \(\operatorname{pd}_A Q<\infty\) for the restriction of \(Q\)
to a right \(A\)-module, then \eqref{eq:phi} is an isomorphism
of graded algebras.
\end{corollary}

\begin{example}
\label[example]{ex:relative}
Let \(D:=\mathbb C[z]/(z^2)\) and \(A:=D[u,v]\), with \(z,u,v\) in
degree one. Let \(G=C_2=\langle g\rangle\) act by \(g\cdot z=z\),
\(g\cdot u=-u\), and \(g\cdot v=-v\). This action is faithful. Since \(D\) is graded Frobenius and \(\mathbb C[u,v]\) is AS-regular,
their noetherian tensor product \(A=D\otimes_{\mathbb C}\mathbb C[u,v]\)
is AS-Gorenstein by \cite[Lemma~6.1(a)]{RRZ}.
The action of \(g\) on \(D\) is trivial, so
\(\hdet_A(g)=\hdet_{\mathbb C[u,v]}(g)=\det(-I_2)=1\) by
\cite[Lemma~6.1(b) and Example~3.9(a)]{RRZ}.
The local ring \(A_{(z,u,v)}\) has Krull dimension \(2\) and
embedding dimension \(3\), so \(\operatorname{gldim} A=\infty\)
by \cite[Proposition~10.110.5]{Stacks}.

For \(H=\mathbb C G\), imposing \(e=(1+g)/2=0\) in the presentation
of \(A\#H\) sets \(g=-1\). The relations \(gu=-ug\) and \(gv=-vg\)
then set \(u=v=0\), leaving \(Q_A\cong A/(u,v)\).
The Koszul complex on the regular sequence \(u,v\) resolves
\(Q_A\) \cite[Lemma~15.31.2]{Stacks}. Its differentials vanish after
tensoring with \(A/(z,u,v)\), so \(\operatorname{pd}_A Q=2\).
Thus \cref{cor:relative} gives the Auslander isomorphism.
The isomorphism also follows from \cite[Theorem~3.5]{BHZ},
since \(A\) is GK-Cohen--Macaulay and \(Q\) is finite-dimensional. Alternatively, one can apply \cite[Theorem~2.3 and Corollary~6.4]{HVZ}.
\end{example}

The hypotheses on \(A\) in \cref{thm:auslander} imply that \(A\)
is a domain by \cite[Theorem~1.2]{CL}. The nonzero nilpotent \(z\)
in \cref{ex:relative} shows that \cref{cor:relative} also applies
to algebras with zero divisors.

\begin{remark}
Semisimplicity gives the normalized integral and the separability
used in \cref{lem:smash-basic}. Two-sided noetherianity is used in \cref{lem:smash-balanced} to
compare torsion along \(A\to R\) and \(A^\op\to R^\op\)
\cite[Proposition~2.8]{LSW} and to apply the balanced dualizing
complex criterion \cite[Theorem~2.21]{LW}. It is also used in
\cref{prop:torsion-known} for the torsion comparison along
\(R\to Q\). Right
noetherianity suffices for the finitely generated syzygies in
\cref{lem:perfect}.

The AS-Gorenstein condition is used in
\cref{lem:smash-balanced,lem:smash-lc}. 
Connectedness gives the
one-dimensional lowest homogeneous component in \cref{lem:smash-lc}
and the identity \(R_0=H\) in \cref{lem:annihilator}.
Triviality of the homological determinant gives \(\nu(I)=I\) by
\cref{lem:stable}. Finite global dimension gives graded-perfectness
of \(Q_R\) by \cref{lem:perfect}, which is also obtained by the weaker
hypothesis in \cref{cor:relative}. Inner faithfulness enters in
the degree-zero vanishing through \cref{lem:tensor-idempotent}.

It would be interesting to extend the primeness argument of
\cite[Theorem~4.7]{LZ}
to the setting of \cref{thm:auslander} with arbitrary homological
determinant. Such an extension would give injectivity of \(\Phi\),
since \(\ker\Phi\) is the left annihilator of the nonzero ideal \(I\).
\end{remark}

The semisimplicity hypothesis in \cref{thm:auslander} is needed
even in global dimension two, as it is shown by the following example.

\begin{example}
\label[example]{ex:taft-plane}
Let \(q\in\mathbb C\) be a primitive cube root of unity and let
\(S=\mathbb C\langle u,v\rangle/(uv-qvu)\), with \(u,v\) in degree one.
This quantum plane is noetherian and AS-regular of global dimension two.
The nonsemisimple Taft algebra \(T=H_3(q)\), where \(g^3=1,\ X^3=0,\ Xg=qgX\) and \(\Delta(g)=g\otimes g\), \(\Delta(X)=g\otimes X+X\otimes1\), acts by
\[
  g\cdot u=qu,\qquad g\cdot v=q^2v,\qquad
  X\cdot u=0,\qquad X\cdot v=u.
\]
This action is inner faithful and has fixed ring
\(B=S^T=\mathbb C[u^3,v^3]\)
\cite[Proposition~2.1(1) and Lemma~2.1(1)]{GWY}.
For \(r=u\otimes v-qv\otimes u\), the diagonal action satisfies
\(g\cdot r=r\) and \(X\cdot r=0\). Thus \(\mathbb C r\) is a trivial
\(T\)-module and \(\hdet_S=\eps_T\) by \cite[Theorem~2.1]{CKWZ16}, see \cite[Definition~1.7]{CKWZ16}.

The monomials \(\{u^iv^j:0\le i,j<3\}\) form a right \(B\)-basis of \(S\).
The \(B\)-linear endomorphism sending \(v\) to \(1\) and the other
basis elements to zero has degree \(-1\). It lies outside the image
of the graded Auslander map because \(S\#T\) is nonnegatively graded.
The same obstruction occurs for a Taft action on a down-up algebra
\cite[Example~6.6]{CGW}.
\end{example}

As a consequence of \cref{thm:auslander}, we obtain the following result.

\begin{corollary}\label[corollary]{cor:hopf-image}
Let \(A\) be as in \cref{thm:auslander}, and let a finite-dimensional
semisimple Hopf algebra \(H\) act homogeneously on \(A\) with
\(\hdet_A=\eps_H\). Let \(J\) be the largest Hopf ideal of \(H\)
annihilating \(A\). Then there is an exact sequence of graded vector
spaces
\[
 0\longrightarrow A\otimes_\kk J\longrightarrow A\#H
 \xrightarrow{\ \Phi\ }\uEnd_{A^H}(A_{A^H})\longrightarrow 0 .
\]
In particular, \(\Phi\) is surjective and is injective precisely when
the action is inner faithful.
\end{corollary}

\begin{proof}
Write \(\pi:H\twoheadrightarrow\bar H:=H/J\).
By \cite[Theorem~2.1 and Proposition~2.10]{BB}, \(\bar H\) is the
Hopf image of the action, and its induced action on \(A\) is inner
faithful.
The algebra \(\bar H\) is semisimple as a quotient of \(H\), and \(A^{\bar H}=A^H\). 

Choose a graded injective resolution of \(A\) as a left
\(A\#\bar H\)-module. Its terms are injective over \(A\) since
\(A\#\bar H\) is free as a right \(A\)-module.
By \cite[Remark~3.8]{RRZ}, restricting this resolution along
\(\operatorname{id}_A\otimes\pi\) computes the \(H\)-action on
the top local cohomology of the left regular \(A\)-module.
Dualizing and using \eqref{eq:eta} gives
\(\eta_{A,H}=\eta_{A,\bar H}\pi\). Since
\(\pi S_H=S_{\bar H}\pi\), we obtain
\(\hdet_{A,H}=\hdet_{A,\bar H}\pi\).
By hypothesis \(\hdet_{A,H}=\eps_H\), and
\(\eps_H=\eps_{\bar H}\pi\). Surjectivity of \(\pi\) now
gives \(\hdet_{A,\bar H}=\eps_{\bar H}\).

The Auslander map $\Phi$ factors as the quotient \(A\#H\twoheadrightarrow
A\#\bar H\), followed by the Auslander isomorphism for \(\bar H\)
from \cref{thm:auslander}. The first map is
\(\operatorname{id}_A\otimes\pi\) on vector spaces, so its kernel is
\(A\otimes_\kk J\).
\end{proof}

\subsection{Tensor products with a trivial factor}
To obtain Auslander isomorphisms beyond the connected graded setting
of \cref{thm:auslander}, we tensor \(A\) with an arbitrary unital
\(\kk\)-algebra \(C\) on which \(H\) acts trivially.
The base-change step uses only finite generation of a module. First, we prove the following easy result.

\begin{lemma}\label[lemma]{lem:end-tensor}
Let \(B,C\) be unital \(\kk\)-algebras and \(M\) a finitely
generated right \(B\)-module. The map
\[
 \End_B(M)\otimes_\kk C\longrightarrow
       \End_{B\otimes_\kk C}(M\otimes_\kk C),
 \qquad
 (f\otimes c)(m\otimes d):=f(m)\otimes cd,
\]
is an algebra isomorphism.
\end{lemma}

\begin{proof}
By the extension-of-scalars adjunction, the assignment
\(F\mapsto F(-\otimes 1)\) identifies the target with
\(\Hom_B(M,M\otimes_\kk C)\), see e.g.\ \cite[12.12]{Wisbauer}. Let \((c_j)_{j\in J}\) be a \(\kk\)-basis of \(C\). With respect to
this basis, the map in the statement becomes the canonical map
\[
  \bigoplus_{j\in J}\Hom_B(M,M)
  \longrightarrow \Hom_B\left(M,\bigoplus_{j\in J} M\right).
\]
This is bijective since \(M_B\) is finitely generated, see e.g.\ \cite[13.9(2)]{Wisbauer}. The formula in the statement
respects composition, so it is an algebra isomorphism.
\end{proof}

\begin{corollary}\label[corollary]{cor:tensor}
Let \(A,H\) satisfy \cref{thm:auslander}, and let \(C\) be any
unital \(\kk\)-algebra. Give \(A\otimes C\) the action
\(h\cdot(a\otimes c)=(h\cdot a)\otimes c\). Then
\((A\otimes C)^H=A^H\otimes C\), and the map
\begin{equation}\label{eq:phi-tensor}
\Phi_C\colon (A\otimes_\kk C)\#H
  \longrightarrow
  \End_{A^H\otimes_\kk C}
       \bigl((A\otimes_\kk C)_{A^H\otimes_\kk C}\bigr),\quad
  \Phi_C\bigl((a\otimes c)\#h\bigr)(x\otimes d)
  =a(h\cdot x)\otimes cd
\end{equation}
is an isomorphism of algebras. If \(C\) is \(\mathbb Z\)-graded,
then \eqref{eq:phi-tensor} is an isomorphism of graded algebras
for the total grading, with \(\uEnd\) in the target.
\end{corollary}

\begin{proof}
The module \(A_{A^H}\) is finitely generated
\cite[Theorem~4.4.2]{Montgomery}, see also \cite[Lemma~2.4(c)]{KKZ}.
The identity \((A\otimes C)^H=A^H\otimes C\) is clear. Under the algebra isomorphism
\((A\otimes_\kk C)\#H\cong(A\#H)\otimes_\kk C\) given by
\((a\otimes c)\#h\mapsto(a\#h)\otimes c\),
\cref{lem:end-tensor} identifies \eqref{eq:phi-tensor} with
\(\Phi\otimes\operatorname{id}_C\).
The latter is an isomorphism by \cref{thm:auslander}. When \(C\) is graded, the formula in \eqref{eq:phi-tensor} shows that
\(\Phi_C\) sends elements of degree \(r\) to endomorphisms of
degree \(r\). Since \(\Phi_C\) is surjective, decomposing a preimage
into homogeneous components expresses every endomorphism as a finite
sum of homogeneous ones. This gives the graded isomorphism.
\end{proof}

\subsection[Filtered algebras]{Filtered algebras}

For filtered Auslander maps, Bao, He and Zhang compare pertinency
with that of the associated graded algebra
\cite[Proposition~3.6]{BHZ2}. Gaddis and Yee obtain a filtered
result in global dimension two \cite[Corollary~17]{GY}. The
following passage from the graded map to the filtered map uses only
finite generation over the invariants and the normalized integral. We obtain the following lifting of the graded Auslander isomorphism.

\begin{corollary}\label[corollary]{cor:filtered}
Let \(C\) be a unital algebra with an exhaustive increasing
multiplicative filtration \(F_nC\), with \(1\in F_0C\) and
\(F_nC=0\) for \(n<0\). Let a finite-dimensional semisimple Hopf
algebra \(H\) act on \(C\) preserving the filtration. If the induced
action on \(G=\operatorname{gr}_F C\) satisfies the hypotheses of
\cref{thm:auslander}, then the map
\begin{equation}\label{eq:phi-filtered}
 \Phi\colon C\#H\longrightarrow \End_{C^H}(C_{C^H}),
 \qquad \Phi(c\#h)(x):=c(h\cdot x)
\end{equation}
is an isomorphism of filtered algebras. The source has filtration
\(F_nC\otimes H\), and a map has filtration degree at most \(s\)
if it sends \(F_nC\) into \(F_{n+s}C\) for every \(n\).
\end{corollary}

\begin{proof}
Set \(B:=C^H\) with the induced filtration and \(E:=\End_B(C_B)\)
with the filtration in the statement. Since \(H\) is semisimple,
taking invariants in
\[
 0\longrightarrow F_{n-1}C\longrightarrow F_nC
   \longrightarrow G_n\longrightarrow 0
\]
gives \(F_nB/F_{n-1}B\cong G_n^H\). Thus \(\operatorname{gr}B=G^H\). The right \(G^H\)-module \(G\) is finitely generated by
\cite[Theorem~4.4.2]{Montgomery}. Since \(F_{-1}B=0\), the filtration
topology of \(B\) is discrete and complete. Hence \(C_B\) is finitely
generated as a filtered module by
\cite[Chapter~I, Proposition~5.3]{NVO}, applied to \(B^\op\).
By \cite[Chapter~I, Lemma~6.1 and Proposition~6.3(2)]{NVO},
the filtration of \(E\) is exhaustive and bounded below. Write \(\sigma_i\) for the quotient map to the degree-\(i\) piece
of the associated graded space. By
\cite[Chapter~I, Lemma~6.4]{NVO}, the map
\[
 \jmath\colon\operatorname{gr}E\longrightarrow
 \uEnd_{G^H}(G_{G^H}),\qquad
 \jmath(\sigma_s(f))(\sigma_n(x))=\sigma_{n+s}(f(x))
\]
is injective. Its formula respects composition. The map \(\Phi\) in \eqref{eq:phi-filtered} is filtered since
\(c(h\cdot x)\in F_{s+n}C\) for \(c\in F_sC\) and \(x\in F_nC\).
Under \(\operatorname{gr}(C\#H)\cong G\#H\), we have
\[
\bigl(\jmath\operatorname{gr}\Phi\bigr)(\sigma_s(c)\#h)(\sigma_n(x))=\sigma_{s+n}\bigl(c(h\cdot x)\bigr)=\sigma_s(c)\bigl(h\cdot\sigma_n(x)\bigr).
\]
The composite is the graded Auslander isomorphism by
\cref{thm:auslander}. Since \(\jmath\) is injective,
\(\operatorname{gr}\Phi\) is an isomorphism. Both filtrations are exhaustive and bounded below. Applying
\cite[Chapter~I, Theorem~4.4(5)]{NVO} to the filtered sequences
\(0\to C\#H\xrightarrow{\Phi} E\) and
\(C\#H\xrightarrow{\Phi} E\to0\) shows that \(\Phi\) is bijective
and that \(\Phi(F_s(C\#H))=F_sE\) for every \(s\).
\end{proof}

\noindent\textbf{Acknowledgments.} The author is a member of the “National Group for Algebraic and Geometric Structures and their Applications” (GNSAGA-INdAM) and is supported by a postdoctoral fellowship at the ULB within the framework of the PDR project “Reconstruction of modules and algebraic objects from closed and monoidal structures on their representation categories” funded by the FNRS under the grant number T.0318.25F (PI J. Vercruysse).

\noindent\textbf{Use of AI.} 
On November 3, 2026, ChatGPT-6 (OpenAI) presented a candidate proof of the conjectured isomorphism in \cref{thm:auslander} after an extended dialogue with the author, whose role consisted mainly in giving feedback on intermediate results and offering suggestions when progress stalled. The author gives primary credit to ChatGPT-6 for finding the
argument underlying the proof of \cref{thm:auslander}. The author verified all AI-generated material, rewrote and expanded it
where necessary, and added explanations to clarify why
the arguments work and how the hypotheses are used. The author takes full responsibility for the content of the paper.

\renewcommand{\bibliofont}{\small}

\end{document}